\documentclass[a4paper,11pt]{article}
\usepackage{hyperref}
\hypersetup{
	colorlinks=true,
	linktoc=all,
	linkcolor=black,     
	citecolor=blue,     
}
\usepackage{amsmath,amssymb,amsthm}
\usepackage{fullpage}
\usepackage{enumitem}
\hypersetup{colorlinks=true,linkcolor=blue,citecolor=blue,urlcolor=blue}
\newtheorem{theorem}{Theorem}[section]

\newtheorem{corollary}[theorem]{Corollary}

\newtheorem{problem}[theorem]{Problem}

\theoremstyle{definition}
\newtheorem{definition}[theorem]{Definition}

\title{\bf On Terlep-Williford graphs}

\author{
	Yulong Miao\footnote{College of Mathematical Sciences, Harbin Engineering University, Harbin 150001, China. Email: {\tt ylmiao@hrbeu.edu.cn}.}
	\and
	Felix Lazebnik\footnote{
		Department of Mathematical Sciences,
		University of Delaware,
		Newark, DE 19716, USA.
		Email: \tt{fellaz@udel.edu}.
	}
	\hspace{2cm}  
	Ye Wang\footnote{Corresponding author. College of Mathematical Sciences, Harbin Engineering University, Harbin 150001, China. Email: {\tt ywang@hrbeu.edu.cn}. Supported by NSFC (No.\ 12471323).}
}
\begin{document}
\date{}
\maketitle
\begin{abstract}
Let $q=p^e$, where $p$ is prime and $e$ is a positive integer, and let $\mathbb{F}_q$ denote the field of $q$ elements. In 2012, Terlep and Williford constructed a family of graphs on  $2q^8$ vertices and $q^9$ edges that, for all sufficiently large characteristics $p$, contained no cycles of length 14. These graphs  provide the best known lower bound for the maximum number of edges in graphs of order $2q^8$ containing no 14-cycles. Their proof relied on a Gr\"obner basis computation using the computer algebra system Magma, together with the Lefschetz principle.
        
We give a computer-free proof that these graphs contain no $14$-cycles for all $q$ with characteristics $p\geq 5$. Our argument associates a $4\times 7$ matrix with a hypothetical $14$-cycle and derives contradictory bounds on its rank.
		
\medskip
		
\end{abstract}

\section{Introduction}

Let $n$ be a positive integer and let $H$ be a graph.
We say a graph $G$ is $H$-free if $G$ contains no subgraph isomorphic to $H$, and we define $\operatorname{ex}(n;H)$ to be the maximum number of edges in any $H$-free graph on $n$ vertices.
The field of extremal graph theory was initiated by Tur\'{a}n's paper~\cite{Tur41}, in which he determines $\operatorname{ex}(n;K_t)$ exactly and shows that there is only one graph attaining the maximum number of edges.
The problems of determining $\operatorname{ex}(n;H)$ for various $H$ are referred to as Tur\'{a}n-type problems.
The celebrated Erd\H{o}s--Stone theorem demonstrated that the result is asymptotically the same if one replaces $K_t$ with any other finite graph $H$ of chromatic number $t > 2$.
The remaining case, in which $H$ is bipartite, has proved difficult in general, and the corresponding class of problems is referred to as degenerate Tur\'an-type problems.
In particular, when $H=C_{2k}$, the even cycle on $2k$ vertices, the magnitude of $\operatorname{ex}(n;C_{2k})$, as a function of $n$, is known only for $k=2, 3$ and $5$.
For each fixed integer $k\geq 2$ with $k\notin\{5,7\}$, the following bounds hold for all sufficiently large $n$:
\begin{equation}\label{eq:bounds}
  c_k'' n^{1+\frac{2}{3k-3+\epsilon}}
  \leq \operatorname{ex}(n;C_{2k})
  \leq c_k' n^{1+\frac{1}{k}},
\end{equation}
where $c_k'$ and $c_k''$ are positive constants depending only on $k$, and $\epsilon=0$ if $k$ is odd and $\epsilon=1$ if $k$ is even.
For $k=5$, the best known lower bound is of the same magnitude as the upper bound, namely $n^{1+\frac{1}{5}}$.
For $k=7$, the best known lower bound, of magnitude $n^{1+\frac{1}{8}}$, is given by Terlep and Williford~\cite{TW12}.
The upper bound in \eqref{eq:bounds} was stated without proof by Erd\H{o}s and proved by Bondy and Simonovits~\cite{BS74}.
The lower bound follows from a result by Lazebnik, Ustimenko, and Woldar~\cite{LUW95}.
For many details on Tur\'an-type problems, degenerate Tur\'an-type problems, and forbidden even cycle problems, see Bollob\'as~\cite{Bol78}, F\"{u}redi and Simonovits~\cite{FS13}, and Lazebnik and Wang~\cite{LW26}.

Finite geometries and finite fields offer a useful setting for many explicit constructions that provide lower bounds on $\operatorname{ex}(n;C_{2k})$: vertices are represented by vectors, and equations on their coordinates specify adjacency.
These representations appeared when researchers tried to coordinatize some finite geometries based on the defining axioms or tried to embed Chevalley group geometries into their corresponding Lie algebras.
See~\cite{TW12} and many references in~\cite{LW26} for the details.
The existence of a hypothetical cycle can then be studied through the solvability of the corresponding system of equations.
Lazebnik and Woldar~\cite{LW01} studied a general framework for a large class of graphs of this kind.
Let us recall the bipartite version of the construction.

\begin{definition}\label{BGamma}
Let $R$ be a nonzero commutative ring with multiplicative identity, and let $m\ge 2$.
For each $2\le i\le m$, let $f_i:R^{2i-2}\to R$ be an arbitrary function.
The bipartite graph $B\Gamma_m=B\Gamma(R;f_2,\ldots,f_m)$ has vertex set $P_m\cup L_m$, where $P_m$ and $L_m$ are two disjoint copies of $R^m$.
Elements of $P_m$ are called points and written as $(p)=(p_1,\ldots,p_m)$; elements of $L_m$ are called lines and written as $[l]=[l_1,\ldots,l_m]$.
A point $(p)$ and a line $[l]$ are adjacent if and only if
\[
p_i+l_i
=
f_i(p_1,l_1,p_2,l_2,\ldots,p_{i-1},l_{i-1}),
\qquad 2\le i\le m.
\]
\end{definition}

An important (and obvious) property of graphs $B\Gamma_m$ is the following: Choosing a vertex and the first coordinate of one of its neighbors determines all the remaining coordinates of that neighbor recursively and uniquely.
Consequently, if $r=|R|$, then $B\Gamma_m$ is $r$-regular, with $2r^m$ vertices and $r^{m+1}$ edges.
In particular, two distinct vertices with a common neighbor have different first coordinates.

From now on, we assume that $R=\mathbb{F}_q$.
Several familiar graph families arise from particular choices of functions $f_i$.
In particular, the following graphs provide magnitude extremal examples for $k=2,3$ and $5$.
They are $B\Gamma_2(\mathbb{F}_q;p_1l_1)$, $B\Gamma_3(\mathbb{F}_q;p_1l_1,p_1l_2)$ and $B\Gamma_5(\mathbb{F}_q; p_1l_1, p_2l_1, p_3l_1, p_2l_3 - p_3l_2)$, respectively.
For their relation to generalized polygons, see~\cite{LW26}.
The representation of $B\Gamma_5$ above is due to J.~Williford (personal communication, 2012).
Other families include Wenger graphs~\cite{LU93,W91}, graphs of high girth $D(k,q)$ by Lazebnik and Ustimenko~\cite{LU95}, and their components $CD(k,q)$ (see~\cite{LUW95}) that, in particular, provide the lower bound in \eqref{eq:bounds}.
For a shorter proof of the lower bound on the girth of $D(k,q)$, see Taranchuk~\cite{T24}.
Some families of graphs $B\Gamma_m (\mathbb{F}_q)$ possess strong expansion properties.
On the expansion properties of Wenger graphs, see Cioab\u{a}, Lazebnik and Li~\cite{CLL14}.
On the expansion properties of $D(k,q)$, see Moorhouse, Sun, and Williford~\cite{MSW17}, and Gupta and Taranchuk~\cite{GupTar24}.

Terlep and Williford~\cite{TW12} introduced a family of bipartite graphs $TW(q)$ using Lie algebras related to generalized Kac--Moody algebras of rank two.
They also described them using the following $B\Gamma_8$ representation.

\begin{definition}\label{tweq}
Let $q$ be a prime power.
The graph $TW(q)$ is defined as $B\Gamma_8(\mathbb{F}_q;f_2,\ldots,f_8) $, where
\begin{equation}\label{eq:TW}
\begin{aligned}
f_2&=p_1l_1,\qquad
f_3=p_1l_2,\qquad
f_4=p_1l_3,\qquad
f_5=p_1l_4,\\
f_6&=p_2l_3-2p_3l_2+p_4l_1,\qquad
f_7=p_1l_6+p_2l_4-3p_4l_2+2p_5l_1,\\
f_8&=2p_2l_6-3p_6l_2+p_7l_1.
\end{aligned}
\end{equation}
\end{definition}

The graph $TW(q)$ is $q$-regular, with $2q^8$ vertices and $q^9$ edges.
It was shown that it is 14-cycle-free provided the characteristic $p$ of $\mathbb{F}_q$ is sufficiently large.
This improved the magnitude of the previous best known lower bound on $\operatorname{ex}(n;C_{14})$ from $n^{1+1/9}$ to $n^{1+1/8}$, moving it closer to the best known upper bound of magnitude $n^{1+1/7}$.
Two other interesting properties of $TW(q)$ are that its
automorphism group acts transitively on paths of length three
and that, for $p\geq 5$, it contains no $2k$-cycles for
$k=2,3,4,5,7$.

The absence of 14-cycles in $TW(q)$ for infinitely many $q$ was established in a remarkable way.
The problem was reduced to showing that a related system of polynomial equations had no solution.
For this, the authors performed a Gr\"{o}bner basis computation using the computer algebra system Magma.
The computation showed that the system had no solutions over the field of algebraic numbers.
The Lefschetz principle~\cite{Mar02} then implied that the system had no solutions over any finite field of sufficiently large characteristic, but this argument did not give an explicit threshold for the characteristic.
Using Gr\"{o}bner basis computations over $\mathbb F_p$, the authors verified the absence of 14-cycles for all prime  $q=p$ between 5 and 97 inclusive, and they expected that it would hold for all finite fields of characteristic 5 or greater.
Lazebnik, Sun, and Wang~\cite[Problem~6]{LSW17} posed the following problem, which Lazebnik and Wang~\cite[Problem~24]{LW26} restated later.

\begin{problem}\label{prob:TW}
Give a computer-free proof that $TW(q)$ contains no cycles of length fourteen for infinitely many prime powers $q$.
\end{problem}

We give a computer-free proof of the following stronger statement.

\begin{theorem}\label{t1}
Let $q=p^e$, where $p\ge5$ is a prime and $e\ge1$ is an integer.
Then $TW(q)$ is $C_{14}$-free.
\end{theorem}

Since $TW(q)$ has $2q^8$ vertices and $q^9$ edges, we obtain the following consequence.

\begin{corollary}\label{c1}
Let $q=p^e$, where $p\ge5$ is a prime and $e\ge1$ is an integer, and let $n=2q^8$.
Then
\[
\operatorname{ex}(n;C_{14})
\ge q^9
=2^{-9/8}n^{9/8}.
\]
\end{corollary}
This paper is organized as follows.
In Section 2, we first present a modified proof that the Wenger
graph $W_4(q)$ is 10-cycle-free and then extend this argument
to show that $TW(q)$ is 14-cycle-free.
The latter argument relies on the existence of certain functions,
which we construct in Section 3.

\section{Proofs}

Let $q=p^e$, where $p\ge5$ is a prime and $e\ge1$ is an integer.
Before proving that $TW(q)$ has no $14$-cycle, we consider the Wenger graph $W_4(q)=B\Gamma_5(\mathbb{F}_q;p_1l_1,p_1l_2,p_1l_3,p_1l_4)$.
This graph was introduced in~\cite{W91} for $q=p$ and, in an equivalent and more general form, for all $q$ in~\cite{LU93}.
See discussions of equivalent definitions in~\cite{CLL14} or in~\cite{LW26}.
The graph $W_4(q)$ contains $8$-cycles but no cycles of length $4$, $6$, or $10$. As $q$ varies, these graphs form an infinite family of $10$-cycle-free graphs, each with $n=2q^5$ vertices and $q^6=(n/2)^{6/5}$ edges. This is the optimal order of magnitude for $k=5$, as noted after~\eqref{eq:bounds}.
The absence of 10-cycles was proved in~\cite{W91} for $q=p$, and the proof when $q$ is a prime power is essentially the same.
Here we present it in a slightly modified way that will motivate our approach to the main result of this paper.
\bigskip

Suppose that $W_4(q)$ contains a $10$-cycle $[l^1](p^1)[l^2](p^2)\cdots[l^5](p^5)[l^1].$
Let $p_j^i$ and $l_j^i$ denote the $j$th coordinates of the point $(p^i) $ and the line $[l^i]$, respectively, with $i$ taken modulo $5$.
In particular, $p_1^2$ is the first coordinate of the second point and $(p_1^2)^2$ is its square.

As the lines $l^{i}$ and $ l^{i+1}$ are both neighbors of the point $p^i$ along the cycle, the adjacency relations in $W_4(q)$ give $p^i_j + l^i_j = p_1^il^i_{j-1} $ and $p^i_j+ l^{i+1}_j = p_1^il^{i+1}_{j-1} $.
This implies that
\[l_j^{i+1}-l_j^i = p_1^i (l_{j-1}^{i+1} - l_{j-1}^{i}) = \cdots = ( p_1^i)^{j-1} (l_1^{i+1} - l_1^{i}).\]
Setting $l^{i+1}_1 - l^i_1 = t_i$, we obtain, assuming $(p_1^i)^0=1$, that for all $j$, $1\le j\le 5$,
\begin{equation} \label{eq:alongcycle}
l_j^{i+1}-l_j^i = t_i( p_1^i)^{j-1}.
\end{equation}
We wish to rewrite the system of equations \eqref{eq:alongcycle} in matrix form.
For a line $[l]=[l_1, \ldots ,l_5]$, let us define a symmetric $3\times 3$ matrix
\[
 S_3([l])=
 \begin{pmatrix}
 l_1&l_2&l_3\\
 l_2&l_3&l_4\\
 l_3&l_4&l_5
 \end{pmatrix}.
\]
Then
\[\Delta_i S_3 = S_3([l^{i+1}]) - S_3([l^{i}])  =
t_i
\begin{pmatrix}
 1& p_1^i& (p_1^i)^2\\
 p_1^i& (p_1^i)^2&(p_1^i)^3\\
( p_1^i)^2& (p_1^i)^3&(p_1^i)^4\\
\end{pmatrix} = t_iv_iv_i^{T},\]
where $v_i=(1,p_1^i, (p_1^i)^2)^T$, $1\le i \le 5$.
This is the matrix form for \eqref{eq:alongcycle} that we had in mind.

Adding matrices $ \Delta_i S_3 $  for all $i$, we obtain

\[0=\sum_{i=1}^5  t_iv_iv_i^{T} = MDM^T,\]
where $D=\operatorname{diag}(t_1,\ldots,t_5)$ and $M$  is a $3\times 5$ matrix given by
 \[
M=
\begin{pmatrix}
1&1&\cdots&1\\
p_1^1&p_1^2&\cdots&p_1^5\\
(p_1^1)^2&(p_1^2)^2&\cdots&(p_1^5)^2\\
\end{pmatrix}.
\]
Note that $t_i\ne 0$ in every case, as two consecutive lines along the 10-cycle have distinct first coordinates.
Therefore, $D$ is nonsingular.
As $ MDM^T=0$, the columns of $M^{\mathsf T}$ lie in the kernel of $MD$ and span a space of dimension $\operatorname{rank}M^{\mathsf T} = \operatorname{rank} M$.
Since $MD$ has five columns and multiplying each column by a nonzero $t_i$ preserves its rank, we have
\[
 \operatorname{rank}M\le\dim\ker(MD)=5-\operatorname{rank}M.
\]
Then $\operatorname{rank}M\le 2$.

At least three of the five points have distinct first coordinates.
Consecutive points share a line and hence have different first coordinates.
If only two values occurred, they would have to alternate around a cyclic sequence of odd length, which is impossible.
This implies that at least three columns of $M$ are linearly independent, as they induce a Vandermonde $3\times 3$ submatrix of $M$.
Hence, $\operatorname{rank}M= 3$.
The resulting contradiction implies that $W_4(q)$ is 10-cycle-free.

\bigskip

We now extend this argument to $TW(q)$. In the case of a $14$-cycle, the same rank argument yields only
$\operatorname{rank}M\leq 3$, which does not contradict the linear independence of the first three rows of $M$.
To obtain a contradiction, we need to construct a fourth row that is linearly independent of the first three.
Suppose
$[l^1](p^1)[l^2](p^2)\cdots[l^7](p^7)[l^1]$
is a 14-cycle in $TW(q)$.
We assume that $i$ in $[l^i]$ and $(p^i)$ is taken modulo $7$.
Since the first four equations in $TW(q)$ coincide with the defining equations of $W_4(q)$, we conclude that for all $i,j$ such that $1\le i\le 7$ and $1\le j\le 5$,
\begin{equation} \label{eq:alongcycle14}
l_j^{i+1}-l_j^i = t_i( p_1^i)^{j-1}.
\end{equation}

Recall that $S_3$ was defined on $L_5$ in such a way that the difference $\Delta_i S_3 = S_3([l^{i+1}]) - S_3([l^{i}])$ produced a symmetric $3\times 3$ matrix of rank 1 for all $i$, $1\le i\le 5$.
As the first four equations in the definitions of $W_4(q)$ and $TW(q)$ are identical, we wish to construct an analogous symmetric $4\times 4$ matrix $S_4([l])$, $[l]\in L_8$, that extends $S_3$ and has the property that the difference $\Delta_i S_4= S_4([l^{i+1}]) - S_4([l^{i}])$ is a symmetric matrix of rank~1.
Using~\eqref{eq:alongcycle14}, we seek a matrix satisfying
\[\Delta_i S_4   =
t_i
\begin{pmatrix}
 1& p_1^i& (p_1^i)^2& h_i\\
 p_1^i& (p_1^i)^2&(p_1^i)^3&p_1^ih_i\\
( p_1^i)^2& (p_1^i)^3&(p_1^i)^4& (p_1^i)^2 h_i\\
h_i&p_1^i h_i &(p_1^i)^2 h_i& h_i^2
\end{pmatrix} = t_i u_iu_i^{T},\]
where $h_i=h((p^i))$ for a function $h$ on the points, $u_i=(1,p_1^i,(p_1^i)^2,h_i)^{\mathsf T}$, and $t_i=l_1^{i+1}-l_1^i$ for $1\le i\le 7$.

With this in mind, for a line $[l]=[l_1,\ldots ,l_8]$, we define a symmetric $4\times 4$  matrix
\[
 S_4([l])=
\begin{pmatrix}
 l_1&l_2&l_3& F_0([l])\\
 l_2&l_3&l_4& F_1([l])\\
 l_3&l_4&l_5& F_2([l])\\
F_0([l])&F_1([l])&F_2([l])&F_3([l])\\
 \end{pmatrix},
\]
where $F_0,F_1,F_2,F_3$ and $h$ must satisfy the following identities for $1\le i\le 7$ and $0\le j\le 2$, with $(p_1^i)^0=1$,
\[
\begin{aligned}
\Delta_i F_j = F_j([l^{i+1}]) - F_j([l^{i}]) &= t_i (p_1^i)^j h_i\quad\text{and}\quad F_3([l^{i+1}]) - F_3([l^{i}]) &= t_i h_i^2.
\end{aligned}
\]

In Section~3, we explicitly construct the functions
$F_0,F_1,F_2,F_3$ satisfying the above identities with $h((p))=p_1p_2-p_3$. Assuming the existence of these functions, we now proceed to prove Theorem~\ref{t1}.
\bigskip

\begin{proof}[Proof of Theorem~\ref{t1}]
Suppose that $TW(q)$ contains a $14$-cycle
$[l^1](p^1)[l^2](p^2)\cdots[l^7](p^7)[l^1].$
As before, $p_j^i$ and $l_j^i$ denote the $j$th coordinates of the $i$th point and the $i$th line, respectively, with $i$ taken modulo $7$.

Let \[ t_i=l_1^{i+1}-l_1^i,\qquad h_i =  p_1^ip_2^i-p_3^i, \qquad
u_i=(1,p_1^i,(p_1^i)^2,h_i)^{\mathsf T}.
\]
Summing the matrix differences over the seven lines  gives
\[
0= \sum_{i=1}^7 \Delta_i(S_4)  =   \sum_{i=1}^7 t_iu_iu_i^{\mathsf T}
= MDM^{T} ,
\]
where the matrix $M$ is formed by the seven columns $u_i$
\[
M=
\begin{pmatrix}
1&1&\cdots&1\\
p_1^1&p_1^2&\cdots&p_1^7\\
(p_1^1)^2&(p_1^2)^2&\cdots&(p_1^7)^2\\
h_1&h_2&\cdots&h_7
\end{pmatrix},
\]
and $D=\operatorname{diag}(t_1,t_2,\ldots,t_7)$ is the diagonal matrix.
For each $i$, the distinct lines $[l^i]$ and $[l^{i+1}]$ share the point $(p^i)$ and hence have different first coordinates, so $t_i\ne 0$.
Hence, $D$ is nonsingular.

As $ MDM^{\mathsf T}=0$, the columns of $M^{\mathsf T}$ lie in the kernel of $MD$ and span a space of dimension $\operatorname{rank}M^{\mathsf T} = \operatorname{rank} M$.
Since $MD$ has seven columns and multiplying each column by a nonzero $t_i$ preserves its rank, we have
\[
 \operatorname{rank}M\le\dim\ker(MD)=7-\operatorname{rank}M.
\]
This implies that $\operatorname{rank}M\le 3$.

As in the case of $W_4(q)$, consecutive points of the cycle  have distinct first coordinates.
Since there are seven points in cyclic order, at least three distinct first coordinates occur.
This implies that at least three columns of $M$ are linearly independent, as they induce a Vandermonde $3\times 3$ submatrix of $M$.
Hence, the first three rows of $M$ are linearly independent.
As $\operatorname{rank}M\le 3$, the fourth row must be a linear combination of them.
This implies that there is a polynomial $G(X) = a + bX + cX^2$ over $\mathbb F_q$ of degree at most two such that $G(p_1^i)=h_i$ for every $i$.

Consider the seven polynomials defined by the seven lines of the 14-cycle:
\[
 H_i(X)=l_1^iX^2-2l_2^iX+l_3^i .
\]
Then, using the adjacency of $[l^i]$ and $(p^i)$ and \eqref{eq:TW}, we obtain
\[
\begin{aligned}
H_i(p_1^i)
 &=p_1^i(l_1^ip_1^i-2l_2^i)+l_3^i
  =p_1^i(l_2^i+p_2^i-2l_2^i)+l_3^i\\
 &=p_1^i(p_2^i-l_2^i)+l_3^i
  =p_1^ip_2^i-p_1^il_2^i+l_3^i\\
 &=p_1^ip_2^i-(p_3^i+l_3^i)+l_3^i
  =p_1^ip_2^i-p_3^i=h_i.
\end{aligned}
\]
Hence, $H_i(p_1^i) = h_i$, and the first row of $S_4([l^{i+1}]) - S_4([l^i])$ implies

\[
\begin{aligned}
H_{i+1}(X)-H_i(X)
 &=(l_1^{i+1}-l_1^i)X^2-2(l_2^{i+1}-l_2^i)X+(l_3^{i+1}-l_3^i)\\
 &=t_iX^2-2t_ip_1^iX+t_i(p_1^i)^2=t_i(X-p_1^i)^2.
\end{aligned}
\]

Let $Q_i(X) = H_i(X) - G(X)$.
Then
\[Q_i(p_1^i) = 0\; \text{ and } \;
Q_{i+1}(X)- Q_i(X) = H_{i+1}(X)  - H_i(X) =  t_i(X-p_1^i)^2.
\]
Evaluating the difference $Q_i-Q_{i-1}$ at $p_1^{i-1}$ gives $Q_i(p_1^{i-1})=Q_{i-1}(p_1^{i-1})=0$.
Since the distinct points $(p^{i-1})$ and $(p^i)$ share the line $[l^i]$, their first coordinates are distinct.
Thus $Q_i$ has the two distinct roots $p_1^{i-1}$ and $p_1^i$.
Since $\deg Q_i\le2$, we can write $Q_i(X)=c_i(X-p_1^{i-1})(X-p_1^i)$.
Substituting these factorizations into the difference identity $Q_{i+1}(X)- Q_i(X) = t_i(X-p_1^i)^2,$ canceling $X-p_1^i$, and then setting $X=p_1^i$ gives
\[
 c_{i+1}(p_1^{i+1}-p_1^i)=-c_i(p_1^i-p_1^{i-1}).
\]
As our indices are considered  modulo $7$, it follows that
\[
 c_i(p_1^i-p_1^{i-1})
 =c_{i+7}(p_1^{i+7}-p_1^{i+6})
 =(-1)^7c_i(p_1^i-p_1^{i-1}) = - c_i(p_1^i-p_1^{i-1}).
\]
Hence, $2c_i(p_1^i-p_1^{i-1}) = 0$.
As $2(p_1^i-p_1^{i-1})\ne0$, we have $c_i=0$ for every $i$, and each $Q_i$ is the zero polynomial.
Therefore, $t_i(X-p_1^i)^2=Q_{i+1}(X)-Q_i(X) \;\text{is the zero polynomial for every } i.$
This implies $t_i=0$ for every $i$, which contradicts $t_i\ne0$.
Thus the four rows of $M$ are linearly independent, contradicting the bound $\operatorname{rank}M\le 3$.
\end{proof}
\medskip

\begin{proof}[Proof of Corollary~\ref{c1}]
The graph $TW(q)$ is bipartite, with each part having $q^8$ vertices.
It is also $q$-regular.
Hence, the number of its edges $e(TW(q))$ is $q^9$.
Therefore,
\[
\operatorname{ex}(n;C_{14})
\ge  e(TW(q)) =  q^9
=2^{-9/8}n^{9/8}.\qedhere
\]
\end{proof}

\section{Finding functions \texorpdfstring{$F_j(l)$}{Fj(l)}}\label{sec3}

In what follows, we construct the functions $h$ and $F_j$ explicitly.
In order to simplify notation, we will write $F_j(l)$ instead of $F_j([l])$, and $\Delta F_j$ for $F_j(l') - F_j(l)$, where $[l']$ and $[l]$ are the lines of a 2-edge path $[l](p)[l']$.
Fix a point $(p)$. 
If $\Delta(G(l))=0$ for every two-edge path $[l](p)[l']$, then $G$ is a function of $(p)$ only.  Consequently, if  $\Delta(G_2(l)-G_1(l)) = 0$, then  $G_1$ and $G_2$ differ by a function of $(p)$ only.
Of course, the operator $\Delta$ is just an analog of the usual derivative.

For convenience, we write $x=p_1$.
The defining system~\eqref{eq:TW} can then be rewritten as
\[
p_j=xg_j(l)+k_j(l),\qquad j=1,\ldots,8,
\]
where the functions $g_j$ and $k_j$ depend only on line coordinates.
For such affine representations of $p_j$ as functions of $x$, we will refer to each $g_j$ as the slope and to $k_j$ as the constant term.
\bigskip

The first four equations in~\eqref{eq:TW} already have the desired form:
\begin{align*}
p_2&=xl_1-l_2,&p_3&=xl_2-l_3,\\
p_4&=xl_3-l_4,&p_5&=xl_4-l_5.
\end{align*}
Substituting into the sixth-coordinate equation gives
\begin{align*}
p_6&=(xl_1-l_2)l_3-2(xl_2-l_3)l_2+(xl_3-l_4)l_1-l_6\\
&=2(l_1l_3-l_2^2)x+l_2l_3-l_1l_4-l_6.
\end{align*}
Similarly,
\begin{align*}
p_7&=xl_6+(xl_1-l_2)l_4-3(xl_3-l_4)l_2+2(xl_4-l_5)l_1-l_7\\
&=(l_6+3l_1l_4-3l_2l_3)x+2l_2l_4-2l_1l_5-l_7.
\end{align*}
Finally, using the expressions for $p_2,p_6,p_7$, we obtain
\begin{align*}
p_8={}&2(xl_1-l_2)l_6-3[2(l_1l_3-l_2^2)x+l_2l_3-l_1l_4-l_6]l_2\\
&+[(l_6+3l_1l_4-3l_2l_3)x+2l_2l_4-2l_1l_5-l_7]l_1-l_8\\
={}&(3l_1l_6-9l_1l_2l_3+6l_2^3+3l_1^2l_4)x\\
&+l_2l_6-3l_2^2l_3+5l_1l_2l_4-2l_1^2l_5-l_1l_7-l_8.
\end{align*}

To summarize, the adjacency relations in~\eqref{eq:TW} are equivalent to $p_j=xg_j(l)+k_j(l)$, where
\begin{align*}
g_1&=1,&k_1&=0,\\
g_2&=l_1,&k_2&=-l_2,\\
g_3&=l_2,&k_3&=-l_3,\\
g_4&=l_3,&k_4&=-l_4,\\
g_5&=l_4,&k_5&=-l_5,\\
g_6&=2l_1l_3-2l_2^2,&k_6&=l_2l_3-l_1l_4-l_6,\\
g_7&=l_6+3l_1l_4-3l_2l_3,&k_7&=2l_2l_4-2l_1l_5-l_7, \\
g_8&=3l_1l_6-9l_1l_2l_3+6l_2^3+3l_1^2l_4,&k_8&= l_2l_6-3l_2^2l_3+5l_1l_2l_4-2l_1^2l_5-l_1l_7-l_8.
\end{align*}

\subsection{Finding \texorpdfstring{$F_0$}{F0} and \texorpdfstring{$h$}{h}}

For $j=2,3,4,5$, the slopes of the corresponding lines $p_j=xg_j +k_j$ are $l_{j-1}$.
Therefore, the equation for $p_6$ naturally suggests $g_6 = 2(l_1l_3 - l_2^2)$ as its slope.
For any nonzero constant $c$, the identities are preserved if we multiply $h,F_0,F_1,F_2$ by $c$ and $F_3$ by $c^2$.
For convenience, we choose
\[F_0(l)=\tfrac12 g_6(l)=l_1l_3-l_2^2.\]
(Here and later, division by constants will be possible, as we assume that the characteristic $p$ of $\mathbb{F}_q$ is at least 5.)

For a two-edge path $[l](p)[l']$, write $t=l'_1-l_1$, $x=p_1$, and $\Delta F=F(l')-F(l)$.
The first four adjacency equations imply
\[\Delta l_j=tx^{j-1},\qquad j=1,\ldots,5.\]
Consequently,
\begin{align*}
\Delta F_0&=(l_1+t)(l_3+tx^2)-(l_2+tx)^2-(l_1l_3-l_2^2)\\
&=t(l_1x^2-2l_2x+l_3)=t(xp_2-p_3).
\end{align*}
This naturally introduces the point function
\[h = h(p)=xp_2-p_3= p_1p_2 - p_3\;\;\text{such that} \;\;\Delta F_0=th.\]

\subsection{Finding \texorpdfstring{$F_1$}{F1}}\nopagebreak[4]

We wish to find $F_1=F_1(l)$ so that
\[ \Delta F_1 = x \Delta F_0 = txh.\]
Since $p_6=xg_6+k_6$ and the point $(p)$ (and hence $x=p_1$) is fixed along the two-edge path $[l](p)[l']$, we have
\[0=x\Delta g_6+\Delta k_6. \]
This implies
\[\Delta k_6= -x\Delta g_6 = -x \Delta (2F_0) = -2txh.\]
As we wish to have $\Delta F_1 = txh$, we define $F_1$ as
\[F_1= -\tfrac12 k_6 = \tfrac12(l_6+l_1l_4-l_2l_3).\]
Substituting $g_6=2F_0$ and $k_6=-2F_1$ into  $p_6=xg_6 + k_6$, we obtain
\begin{equation}\label{eq:p6}
  p_6=2(xF_0-F_1).
\end{equation}

\subsection{Finding \texorpdfstring{$F_2$}{F2}}

We wish to find $F_2=F_2(l)$ so that
\[ \Delta F_2 = x \Delta F_1 = tx^2h.\]

Then $\Delta(xF_1 - F_2) = x \Delta F_1 - \Delta F_2 = 0$.
This suggests looking for $F_2$ in the form $F_2=xF_1+A_0(p)$, where $A_0$ depends only on the coordinates of $(p)$, including $p_1=x$.
In other words, we are looking for a function of point coordinates whose affine representation in \(x\) has a slope proportional to \(F_1\).

We already have $p_6=2(xF_0-F_1)$.
We wish to obtain an analogous relation $K_2(p)=c(xF_1-F_2)$, where \(K_2(p)\) depends only on the point coordinates and \(c\ne 0\).
The constant term of that representation will then give us \(F_2\), just as the constant term in the expression for \(p_6\) gave us \(F_1\).

We know that  $p_7= xg_7 + k_7 = x(l_6+3l_1l_4-3l_2l_3)+k_7(l)$.
Since
\[
2F_1=l_6+l_1l_4-l_2l_3,
\]
the coefficients of the three monomials
\[
l_6,\qquad l_1l_4,\qquad l_2l_3
\]
in the slope of \(p_7\) are not in the desired proportions.
We need to correct these coefficients.

Recall that
\[
\begin{aligned}
p_2&=xl_1-l_2,\\
p_3&=xl_2-l_3,\\
p_4&=xl_3-l_4.
\end{aligned}
\]
Which products of these point coordinates can produce the monomial \(xl_1l_4\)?

Since \(xl_1\) occurs in \(p_2\) and \(-l_4\) occurs in \(p_4\), the natural candidate is $p_2p_4.$
Similarly, to produce the monomial \(xl_2l_3\), we can use \(p_3^2\), as well as \(p_2p_4\).
Indeed,
\[
\begin{aligned}
p_2p_4
&=x^2l_1l_3-x(l_1l_4+l_2l_3)+l_2l_4,\\
p_3^2
&=x^2l_2^2-2xl_2l_3+l_3^2.
\end{aligned}
\]
Both expressions introduce unwanted quadratic terms in \(x\).
But we already have a point-only expression containing precisely these quadratic monomials:
\[
xp_6=2x^2(l_1l_3-l_2^2)-2xF_1.
\]
Thus, we are led to consider the three monomials
\[
p_2p_4,\qquad p_3^2,\qquad xp_6.
\]

We do this by introducing undetermined coefficients in $K_2(p)$.
Let
\[
K_2(p)=p_7+A p_2p_4+B p_3^2+Cxp_6,
\]
where \(A,B,C\in\mathbb F_q\) are to be determined.

Substituting the affine representations gives
\[
\begin{aligned}
K_2(p)
= x^2\big((A+2C)l_1l_3+(B-2C)l_2^2\big) +x\big((1-C)l_6\\
 +(3-A-C)l_1l_4  +(-3-A-2B+C)l_2l_3\big)+k_7+A l_2l_4+B l_3^2.
\end{aligned}
\]
We now impose two requirements.

First, we require that \(K_2(p)\) be affine in \(x\).
For this, the coefficients of \(x^2l_1l_3\) and \(x^2l_2^2\) must vanish.
Hence, $A+2C=0$ and $B-2C=0$.
Therefore, $A=-2C$, $B=2C$, and $B=-A$.

Second, we require that the coefficient of $x$ in $K_2(p)$ be proportional to $F_1$.
After we substitute \(A=-2C\) and \(B=2C\), the slope becomes
\[
(1-C)l_6+(3+C)l_1l_4-(3+C)l_2l_3.
\]
Recall that
\[
2F_1=l_6+l_1l_4-l_2l_3.
\]
For the slope to be proportional to \(F_1\), we must have $1-C=3+C$.
Consequently, we obtain $C=-1, A=2, B=-2$.
All the coefficients have now been determined.

The resulting slope is
\[
2l_6+2l_1l_4-2l_2l_3=4F_1.
\]

Thus, we obtain
\[
K_2(p)
=p_7+2p_2p_4-2p_3^2-xp_6
=4xF_1+k_7+2l_2l_4-2l_3^2.
\]
Following exactly the same principle that produced \(F_1\), we define \(F_2\) as the negative normalized constant term:
\[
F_2=-\frac14\left(k_7+2l_2l_4-2l_3^2\right).
\]
Since $k_7=2l_2l_4-2l_1l_5-l_7,$ we obtain
\[
F_2=\frac14
\left(l_7+2l_1l_5-4l_2l_4+2l_3^2\right).
\]
Our construction therefore gives
\[
p_7+2p_2p_4-2p_3^2-xp_6
=4(xF_1-F_2).
\]
Subtracting this identity for two lines incident with the same point confirms that
\[
\Delta F_2=x\Delta F_1=tx^2h.
\]

\subsection{Finding \texorpdfstring{$F_3$}{F3}}

The defining property of $F_3=F_3([l])$ is $\Delta F_3=th^2$.
Let us  recall that $h$ has been determined:  $h=xp_2-p_3$.
Therefore,
\[
\begin{aligned}
th^2
&=(xp_2-p_3)th\\
&=p_2(txh)-p_3(th)\\
&=p_2\Delta F_1-p_3\Delta F_0.
\end{aligned}
\]
Since $p_2$ and $p_3$ remain constant along the two-edge
path $[l](p)[l']$, we have
\[
th^2=\Delta(p_2F_1-p_3F_0).
\]
To construct a function $F_3$ satisfying $\Delta F_3=th^2$,
it remains to eliminate the point coordinates from
$p_2F_1-p_3F_0$.
We therefore seek a function \(K_3(p)\), depending only on point coordinates, such that
\[
F_3(l)=p_2F_1(l)-p_3F_0(l)+K_3(p)
\]
is independent of the choice of the point incident with \([l]\).

From the defining equations for $TW(q)$, we have $p_2=xl_1-l_2$ and $p_3=xl_2-l_3.$
Hence
\[
\begin{aligned}
p_2F_1-p_3F_0
=x(l_1F_1-l_2F_0)
-l_2F_1+l_3F_0.
\end{aligned}
\]
This expression is affine in \(x\), and its slope is $A(l)=l_1F_1-l_2F_0$.
As we have done with the other $F_j$, we will try to find a point-only expression whose slope is proportional to \(A(l)\).

In order to introduce $F_0$ and $F_1$ into the slope $g_8(l)$ in $p_8= xg_8 +k_8$, we rewrite the last adjacency equation in~\eqref{eq:TW} as
\[
p_8= 2p_2l_6-3p_6l_2+p_7l_1 - l_8.
\]
As $p_j = xg_j + k_j$, taking $j=2,6,7$, we eliminate the corresponding $p_j$ from the expression for $p_8$ above.
Combining the coefficients of \(x\) gives
\[
g_8=2g_2l_6-3g_6l_2+g_7l_1.
\]
Recalling that
\[
g_2=l_1,\;\;
g_6=2F_0\;\;\text{and}\;\;
g_7=l_6+3l_1l_4-3l_2l_3,
\]
and substituting these expressions into $g_8=2g_2l_6-3g_6l_2+g_7l_1$, we obtain
\[
\begin{aligned}
g_8&=2l_1l_6-6l_2F_0+l_1(l_6+3l_1l_4-3l_2l_3)\\
   &=3l_1(l_6+l_1l_4-l_2l_3)-6l_2F_0.
\end{aligned}
\]
But we already know that
\[
2F_1=l_6+l_1l_4-l_2l_3.
\]
Therefore,
\[
g_8=6(l_1F_1-l_2F_0), \;\;\text{and so}\;\;  A(l) = \frac{1}{6} g_8.
\]
This is precisely six times the slope \(A(l)\) that we wanted to eliminate.

We now have two affine expressions:
\[
\begin{aligned}
p_2F_1-p_3F_0
&=xA(l)-l_2F_1+l_3F_0,\\[4pt]
\frac16p_8
&=xA(l)+\frac16k_8(l).
\end{aligned}
\]
They have identical slopes.
Their difference is therefore independent of \(x\).

This immediately suggests defining $K_3(p) = -\frac16p_8$, which gives
\[
F_3=p_2F_1-p_3F_0-\frac16p_8.
\]
Equivalently, in terms of line coordinates alone,
\[
F_3=-l_2F_1+l_3F_0-\frac16k_8.
\]
Substitution of the explicit expressions for $F_0,F_1$, and $k_8$ yields
\[
F_3=\frac16\big(l_8-4l_2l_6+l_1l_7
+2l_1^2l_5-8l_1l_2l_4+6l_1l_3^2\big).
\]
The verification that $\Delta F_3 = th^2$ is immediate:
\[
\begin{aligned}
\Delta F_3=p_2\Delta F_1-p_3\Delta F_0=t(xp_2-p_3)h=th^2.
\end{aligned}
\]
\bigskip

\noindent  {\bf Remark. } A few days ago we learned that an alternative computer-free proof of Theorem~\ref{t1} appeared in 
 a very recent preprint by Quintero~\cite[Theorem~1]{Q26}.  The method used  in the preprint is different from ours.

\section*{Declaration of generative AI use}
The main idea underlying the proof of Theorem \ref{t1}, 
namely the  introduction of the matrix $S_4$,
as well as the demonstration that the related $4\times 7$ matrix $M$ has rank 4,  
was proposed by ChatGPT during the development of this work. 
The authors take full responsibility for the mathematical arguments, conclusions, and final content of this paper.

\end{document}